\documentclass[12pt,a4paper,reqno]{amsart}

\usepackage{microtype}
\usepackage[hmargin=35mm,vmargin=30mm]{geometry}
\usepackage{amsmath,amssymb,amsthm,mathtools}
\usepackage{enumitem}
\usepackage{array}
\usepackage{mathrsfs,needspace}
\usepackage{tikz-cd}
\usepackage{hyperref}
\usepackage[nameinlink,capitalise]{cleveref}

\hypersetup{
  hidelinks,
  pdftitle={Shifting numbers of positive products of spherical twists on K3 surfaces},
  pdfauthor={Zi Wang}
}

\allowdisplaybreaks

\makeatletter
\newcommand{\declarationheading}{\@startsection{subsection}{2}{\z@}%
  {\baselineskip}{.25\baselineskip}{\normalfont\bfseries\raggedright}*}
\makeatother

\newtheorem{theorem}{Theorem}[section]
\newtheorem{maintheorem}{Theorem}
\crefname{maintheorem}{Theorem}{Theorems}
\Crefname{maintheorem}{Theorem}{Theorems}
\newtheorem{proposition}[theorem]{Proposition}
\newtheorem{lemma}[theorem]{Lemma}
\newtheorem{corollary}[theorem]{Corollary}

\theoremstyle{definition}
\newtheorem{definition}[theorem]{Definition}

\newcommand{\Db}{\mathrm D^{\mathrm b}}
\newcommand{\Coh}{\mathrm{Coh}}
\newcommand{\OO}{\mathcal O}
\newcommand{\Aut}{\operatorname{Aut}}
\newcommand{\Hom}{\operatorname{Hom}}
\newcommand{\Ext}{\operatorname{Ext}}
\newcommand{\RHom}{\mathbf R\!\operatorname{Hom}}

\newcommand{\Cone}{\operatorname{Cone}}
\newcommand{\id}{\mathrm{id}}
\newcommand{\hcat}{h_{\mathrm{cat}}}
\newcommand{\hpol}{h_{\mathrm{pol}}}
\newcommand{\eps}{\varepsilon}

\newcommand{\CC}{\mathbb C}
\newcommand{\HH}{\mathcal H}

\newcommand{\PP}{\mathbf P}
\newcommand{\Gr}{\operatorname{Gr}}

\title[Shifting numbers on K3 surfaces]{Shifting numbers of positive products of spherical twists on K3 surfaces}
\author[Z. Wang]{Zi Wang}
\address{Department of Mathematics, The Hong Kong University of Science and Technology}
\email{zwanghk@connect.ust.hk}
\date{}

\begin{document}

\begin{abstract}
We study the shifting numbers of products of spherical twists with exponents
at least two for collections of spherical bundles on K3 surfaces with
pairwise vanishing $\Ext^1$. If the surface has Picard rank one or the Hom
groups satisfy an ordering condition, we compute the lower shifting number
and give a lower bound for the difference between the upper and lower
shifting numbers. If the categorical entropy of such a product vanishes,
its polynomial categorical entropy is at least one.
\end{abstract}
\maketitle

\section{Introduction}

Let $X$ be a smooth projective complex K3 surface and let
$T_S$ be the twist about a spherical object $S\in\Db(X)$.
For a fixed collection $\mathscr S$ of spherical bundles, we study the shifting
numbers of positive products
\[
 \Phi \simeq T_{S_{i_1}}^{m_1}\circ\cdots\circ T_{S_{i_\ell}}^{m_\ell},
 \qquad \ell\ge1,\quad S_{i_j}\in\mathscr S,
\]
under the assumption that $m_j\ge2$ for every $j$.

Fan and Filip introduced the upper and lower shifting numbers $\tau^+(\Phi)$
and $\tau^-(\Phi)$ of an autoequivalence $\Phi$ \cite{FF}.
These numbers record the asymptotic extreme shifts $j$ for which
$\Hom(G,\Phi^nG[-j])\ne0$, where $G$ is a split generator.
Fan and Filip compute the shifting numbers
of $T_S$ when $S^\perp$ contains a nonzero object \cite[Theorem~3.2.2]{FF}.
On a K3 surface, Fan obtains the same formula without this assumption
\cite[Corollary~3.7 and the proof of Corollary~3.8]{Fan}.
Fan and Filip also compute the shifting numbers of certain words of arbitrary
length in two spherical twists in the $N$-Calabi--Yau categories of type $A_2$ for $N\ge3$
\cite[Proposition~4.3.7]{FF}.
On a K3 surface, we consider the shifting numbers of reduced words of
arbitrary length in any number of distinct spherical twists under some
conditions. The order of the spherical bundles in the word will affect the lower shifting number.
The main result of this paper is the following:

\begin{maintheorem}[Theorem~\ref{even:thm:dynamics}]\label{thm:intro:shifting}
Let $S_1,\ldots,S_N$ be pairwise nonisomorphic spherical vector
bundles on $X$ with $\Ext^1(S_i,S_j)=0$ for all $i,j$. Suppose that
$\operatorname{Pic}(X)=\mathbb Z H$ with $H$ ample, or that the
bundles can be ordered so that
\[
 \Hom(S_i,S_j)\ne0,\qquad \Hom(S_j,S_i)=0\qquad(i<j).
\]
Use this ordering, or increasing $H$-slope in the Picard-rank-one
case. Let
$\Phi=T_{E_1}^{m_1}\circ\cdots\circ T_{E_n}^{m_n}$, where
$E_i=S_{p_i}$, $n\ge2$, and the $m_i$ are integers at least two.
Set $p_{n+1}=p_1$.
Assume that the word is cyclically reduced, meaning that $p_i\ne p_{i+1}$
for $1\le i\le n$. Define the number of descents in the displayed order by
\[
 d_\Phi=\#\{i:1\le i\le n,\ p_i>p_{i+1}\},\qquad
 D_\Phi=\sum_{i=1}^n(m_i-2)+2d_\Phi .
\]
Then
\[
 \tau^-(\Phi)=-D_\Phi,\qquad
 \tau^+(\Phi)-\tau^-(\Phi)\ge d_\Phi\ge1.
\]
\end{maintheorem}

Shifting numbers are closely related to categorical entropy and polynomial
categorical entropy. The strict gap in Theorem~\ref{thm:intro:shifting} gives
$\hpol(\Phi)\ge1$ when $\hcat(\Phi)=0$, as shown in
Proposition~\ref{even:prop:zero-polynomial}. This provides evidence for an
affirmative answer to Fan and Lai's related question on K3 surfaces of
Picard rank one \cite[Question~6.7]{FanLai}.

\subsection*{Organization of the paper}
Section~\ref{sec:preliminaries} recalls the entropy and shifting-number
formulas and the dg description of spherical twists.
Sections~\ref{even:sec:positive-cohomology}
and~\ref{even:sec:positive-dynamics} study the extreme cohomology
degrees for exponents at least two and prove
Theorem~\ref{thm:intro:shifting}.

\subsection*{Notation and conventions}
\begin{itemize}
\item
Throughout, $X$ is a smooth projective complex K3 surface, $k=\CC$,
and $\mathcal D=\Db(X)$ is the bounded derived category of coherent sheaves.
\item
We write $\Ext^j(M,N)=\Hom_{\mathcal D}(M,N[j])$.
All complexes are cochain complexes with the convention $V[s]^i=V^{i+s}$.
\end{itemize}

\declarationheading{Acknowledgements}
The author thanks his advisor, Professor Wei-Ping Li, for his constant
encouragement and many helpful discussions.

\declarationheading{AI Declaration}
All proofs in this paper are entirely the author's own work.
GPT-6 provided the counterexample in Section~\ref{even:subsec:line-bundles}.
The author also used GPT-6 to check the manuscript for spelling and
grammatical errors and to polish the exposition. The author takes full
responsibility for the mathematical arguments and the final text.

\section{Preliminaries}\label{sec:preliminaries}
\subsection{Spherical twists on a K3 surface}
Since $\omega_X\simeq\OO_X$, the Serre functor of $\mathcal D$ is $[2]$.

\begin{definition}[{\cite[Definition~1.1(a)]{ST}}]\label{def:spherical-object}
An object $S\in\Db(X)$ is called \emph{spherical} if
\[
 \Ext^j(S,S)\simeq
 \begin{cases}
   k, & j=0,2,\\
   0, & j\notin\{0,2\}.
 \end{cases}
\]
\end{definition}

In particular, every line bundle on $X$ is spherical. For a spherical
object $S$, the evaluation triangle defines the spherical twist
$T_S$, an exact autoequivalence by \cite[Theorem~1.2]{ST}:
\begin{equation}\label{eq:twist-triangle}
 \RHom(S,M)\otimes_k S\xrightarrow{\operatorname{ev}} M
 \longrightarrow T_S(M)\longrightarrow (\RHom(S,M)\otimes_k S)[1].
\end{equation}
We use $T_S(S)\simeq S[-1]$ and $T_{S[a]}\simeq T_S$ for $a\in\mathbb Z$
\cite[\S2b]{ST}\cite[Lemma~8.21]{HuyFM}.

The Mukai vector of $M\in\mathcal D$ is
$v(M)=\operatorname{ch}(M)\sqrt{\operatorname{td}(X)}$.
For vectors $(r,D,s)$ and $(r',D',s')$, the Mukai pairing is
$\langle(r,D,s),(r',D',s')\rangle=D\cdot D'-rs'-r's$.
Riemann--Roch gives
\[
 \chi(M,N):=\sum_j(-1)^j\dim_k\Ext^j(M,N)
 =-\langle v(M),v(N)\rangle .
\]

\subsection{Entropy and shifting numbers}
An object $G$ is a split generator if $\operatorname{thick}(G)=\mathcal D$,
where $\operatorname{thick}(G)$ denotes the full triangulated subcategory
generated by $G$ and closed under direct summands. Such generators exist
on $X$ by \cite[Theorem~3.1.4]{BVdB}. We use two ways to estimate entropy,
one from towers of cones and the other from total Ext dimensions.
To define entropy, we first introduce the concept of categorical complexity.

\begin{definition}[{\cite[Definition~2.1]{DHKK}}]\label{p3:2.4}
Let $E,F\in\mathcal D$. For $t\in\mathbb R$, the \emph{categorical
complexity} of $F$ with respect to $E$ is
\[
 \delta_t^{\mathcal D}(E,F)
 =\inf\left\{\sum_{i=1}^m e^{k_it}\ \middle|\
 \begin{array}{l}
  F_0=0,\quad F_m\simeq F\oplus F',\quad F'\in\mathcal D,\\
  F_{i-1}\longrightarrow F_i\longrightarrow E[k_i]
       \longrightarrow F_{i-1}[1]\\
  \text{is a distinguished triangle}\quad(1\le i\le m)
 \end{array}\right\}
\]
if $F\ne0$, and $\delta_t^{\mathcal D}(E,0)=0$.
If $F\notin\operatorname{thick}(E)$, the infimum is taken over the
empty set and is $+\infty$.
\end{definition}

\begin{definition}\label{def:entropy-functions}
Let $\Phi$ be an exact autoequivalence of $\mathcal D$ and let $G$ be a
split generator. The \emph{categorical entropy function} of $\Phi$
\cite[Definition~2.4]{DHKK} and its \emph{polynomial categorical entropy
function} \cite[Definition~2.4]{FFO} are given, for $t\in\mathbb R$, by
\[
 \begin{aligned}
 h_t(\Phi)&=\lim_{n\to\infty}\frac{\log\delta_t(G,\Phi^nG)}{n},\\
 h_t^{\mathrm{pol}}(\Phi)&=\limsup_{n\to\infty}
 \frac{\log\delta_t(G,\Phi^nG)-n h_t(\Phi)}{\log n}.
 \end{aligned}
\]
Both functions are independent of the split generator $G$
\cite[Lemma~2.5]{DHKK} \cite[Lemma~2.6]{FFO}.
At $t=0$, we call $\hcat(\Phi):=h_0(\Phi)$ the \emph{categorical entropy}
and $\hpol(\Phi):=h_0^{\mathrm{pol}}(\Phi)$ the \emph{polynomial categorical
entropy} of $\Phi$.
\end{definition}

We write $\iota(M,N)=\sum\limits_{j\in\mathbb Z}\dim_k\Ext^j(M,N)$ for the
total Ext dimension from $M$ to $N$.
By Serre duality, $\iota(M,N)=\iota(N,M)$. Since $X$ is smooth and
projective, there exist constants $c,C>0$ such that for every $M\in\Db(X)$,
\[
 c\,\iota(G,M)\leq\delta_0(G,M)\leq C\,\iota(G,M).
\]
Consequently $\delta_0(G,\Phi^nG)$ may be replaced by
$\iota(G,\Phi^nG)$ in both formulas at $t=0$
\cite[Theorem~2.6 and (9)]{DHKK}\cite[Lemma~2.7]{FFO}.

\begin{proposition}[{\cite[Lemmas~2.9--2.11]{FFO}}]\label{p3:2.11}
Categorical entropy and polynomial categorical entropy are invariant under
conjugation and inversion on $\Aut(\Db(X))$. For each integer $m>0$,
\[
 \hcat(\Phi^m)=m\hcat(\Phi),\qquad
 \hpol(\Phi^m)\le\hpol(\Phi).
\]
The second relation is an equality if the limsup defining
$\hpol(\Phi)$ is a limit.
\end{proposition}

Shifting numbers measure the asymptotic extremes of the nonzero Ext
degrees. We will compute them using the standard cohomology sheaves.

For a nonzero object $M\in\Db(X)$, let $\HH^i(M)$ denote its standard
cohomology sheaf and put
\[
 \inf M=\min\{i:\HH^i(M)\ne0\},\qquad
 \sup M=\max\{i:\HH^i(M)\ne0\}.
\]
For a bounded complex of vector spaces, the same notation refers to
ordinary cohomology $H^i$. Thus
$\inf(M[a])=\inf M-a$ and $\sup(M[a])=\sup M-a$.
We now define the upper and lower shifting numbers of an autoequivalence of $\Db(X)$.

\begin{definition}
\label{def:shifting-numbers}
Let $X$ be a smooth projective variety over $\mathbb C$, let $G$ be a
split generator of $\Db(X)$, and let $\Phi$ be an autoequivalence.
For objects $A,B$ with $\RHom(A,B)\ne0$, define
\begin{align*}
 \eps^+(A,B)
 &=\max\{r\in\mathbb Z:\Hom(A,B[-r])\ne0\}
   =-\inf\RHom(A,B),\\
 \eps^-(A,B)
 &=\min\{r\in\mathbb Z:\Hom(A,B[-r])\ne0\}
   =-\sup\RHom(A,B).
\end{align*}
The upper and lower shifting numbers are
\begin{equation}\label{eq:shifting-definition}
 \tau^+(\Phi)=\lim_{n\to\infty}\frac{\eps^+(G,\Phi^nG)}{n},\qquad
 \tau^-(\Phi)=\lim_{n\to\infty}\frac{\eps^-(G,\Phi^nG)}{n}.
\end{equation}
These limits exist, are finite and do not depend on the split generator $G$
\cite[Definition~2.1.2, Theorem~2.1.7 and Definition~2.1.8]{FF}.
\end{definition}

For calculations on $\Db(X)$,
\cite[Theorem~2.1]{FanT} identifies the same limits using cohomology sheaves:
\begin{equation}\label{even:eq:shifting-cohomology}
 \tau^+(\Phi)=-\lim_{n\to\infty}\frac{\inf\Phi^nG}{n},\qquad
 \tau^-(\Phi)=-\lim_{n\to\infty}\frac{\sup\Phi^nG}{n}.
\end{equation}
Thus the highest nonzero cohomological degree determines the lower
shifting number. Both shifting numbers are invariant under conjugation,
as follows from independence of the split generator.

The shifting numbers bound the categorical entropy function $h_t(\Phi)$.
Fan and Filip \cite[Theorem~2.1.7]{FF} prove that
\[
\begin{aligned}
 t\tau^+(\Phi)&\le h_t(\Phi)\le h_0(\Phi)+t\tau^+(\Phi) && (t\ge0),\\
 t\tau^-(\Phi)&\le h_t(\Phi)\le h_0(\Phi)+t\tau^-(\Phi) && (t\le0).
\end{aligned}
\]

\subsection{Twisted complexes for compositions of twists}
\label{sec:twisted-complex-prelim}
We use the dg enhancement $\mathcal C=\operatorname{Perf}_{\mathrm{dg}}(X)$
of $\mathcal D$.
For each object $a\in\mathcal C$, let $h_a$ denote the right dg module
given by $h_a(b)=\mathcal C(b,a)$. Tensoring with a dg $\mathcal C$-bimodule
$\mathsf K$ defines the functor $(-)\otimes_{\mathcal C}^{\mathbf L}\mathsf K$
on the derived category of right dg $\mathcal C$-modules. For $h_a$, the
dg Yoneda lemma gives a natural isomorphism
\[
 (h_a\otimes_{\mathcal C}^{\mathbf L}\mathsf K)(b)\simeq\mathsf K(a,b)
 \qquad (b\in\mathcal C).
\]
For the diagonal bimodule $\mathsf I$, the right-hand side is
$\mathsf I(a,b)=\mathcal C(b,a)=h_a(b)$, so $\mathsf I$ represents the
identity functor.

For a spherical object $E$, put $Q_E(M)=\RHom_X(E,M)\otimes_k E$.
The bimodule $\mathsf Q_E$ representing $Q_E$ and its map to
$\mathsf I$ are given by
\[
 \mathsf Q_E(a,b)=\mathcal C(E,a)\otimes_k\mathcal C(b,E)
 \xrightarrow{\varepsilon_E}\mathcal C(b,a),\qquad
 f\otimes g\longmapsto f\circ g .
\]
It follows from \eqref{eq:twist-triangle} that
$\mathsf K_E=\Cone(\varepsilon_E:\mathsf Q_E\to\mathsf I)$ represents
$T_E$. To determine the extreme cohomology sheaves of a product of twists,
we expand the tensor product of their evaluation cones. In each term of
this expansion, the $i$th cone $\mathsf K_{E_i}$ contributes either
$\mathsf I$ or $\mathsf Q_{E_i}[1]$. The $r$th step of the filtration
is the sum of all terms in which at most $r$ cones contribute the shifted
summand.
To describe this filtration, we introduce the notion of a finite one-sided twisted complex.

\begin{definition}[{\cite[Definitions~3.1 and~3.3]{AL}}]\label{def:twisted-complex}
A \emph{finite one-sided twisted complex} consists of shifted dg modules
$M_0,\ldots,M_N$ and a matrix $q=(q_{ij})$ of degree-one maps
$q_{ij}:M_j\to M_i$, with $q_{ij}=0$ unless $i<j$, such that
\[
 (d_{\oplus}+q)^2=0,\qquad d_{\oplus}=\bigoplus_{i=0}^N d_{M_i}.
\]
Its \emph{totalization} is the dg module
$\operatorname{Tot}(M_\bullet,q)=(\bigoplus_{i=0}^N M_i,d_{\oplus}+q)$.
\end{definition}

A term $C^p$ in external degree $p$ contributes
$C^p[-p]$ to the totalization.
The following is easy and natural.

\begin{proposition}
\label{prop:dg-totalization-filtration}
For a finite twisted complex as above, let
$F_r=\bigoplus_{i=0}^rM_i$ with the induced differential. Then
\[
 F_{r-1}\longrightarrow F_r\longrightarrow M_r\longrightarrow F_{r-1}[1]
\]
is a distinguished triangle. A morphism preserving these filtrations
and inducing a quasi-isomorphism on each quotient is a
quasi-isomorphism on totalizations.
If these objects belong to $\Db(X)$ and every $M_r$ lies in
$D^{\le d}(X)$, then $\operatorname{Tot}(M_\bullet,q)$ also lies in
$D^{\le d}(X)$; the analogous assertion holds for $D^{\ge d}(X)$.
\end{proposition}

\begin{proof}
The upper triangular differential preserves $F_r$, and
$F_r/F_{r-1}=M_r$ as dg modules. The resulting short exact sequences
give the triangles. Apply their cohomology sequences inductively;
for a filtered morphism apply the same argument to its cone.
\end{proof}

We first consider the case of two spherical twists $T_U$ and $T_V$.
Expanding the tensor product of the
evaluation cones $\mathsf K_U$ and $\mathsf K_V$ gives a three-term twisted
complex whose totalization represents $T_V\circ T_U$.
For a word of $\ell$ twists, Lemma~\ref{lem:dg-word-expansion} describes
the filtration on the tensor product of the $\ell$ evaluation cones.

\begin{proposition}[{\cite[Proposition~3.1.1, diagram~(32)]{Bar}}]
\label{prop:dg-two-twists}
For spherical objects $U,V$, the bimodule of $T_V\circ T_U$ is
$\mathsf K_U\otimes_{\mathcal C}^{\mathbf L}\mathsf K_V$.
After choosing homotopically flat models, it is the totalization
of the following three terms in the indicated external degrees:
\begin{equation}\label{even:eq:two-cone-totalization}
 \underset{-2}{\mathsf Q_U\otimes_{\mathcal C}^{\mathbf L}\mathsf Q_V}
 \xrightarrow{d_1}
 \underset{-1}{\mathsf Q_V\oplus\mathsf Q_U}
 \xrightarrow{d_2}\underset{0}{\mathsf I},
\end{equation}
where
\[
 d_1=\begin{pmatrix}\varepsilon_U\otimes\id\\-\id\otimes\varepsilon_V\end{pmatrix},
 \qquad d_2=(\varepsilon_V,\varepsilon_U),\qquad d_2d_1=0.
\]
On an object $M$, the term in external degree $-2$ becomes
\[
 Q_VQ_U(M)\simeq
 \RHom_X(U,M)\otimes_k\RHom_X(V,U)\otimes_k V.
\]
\end{proposition}

\begin{proof}
The evaluation maps give the commutative square
\[
\begin{tikzcd}[column sep=large,row sep=large]
\mathsf Q_U\otimes_{\mathcal C}^{\mathbf L}\mathsf Q_V
 \arrow[r,"\varepsilon_U\otimes\id"]
 \arrow[d,"\id\otimes\varepsilon_V"']
 &\mathsf Q_V\arrow[d,"\varepsilon_V"]\\
\mathsf Q_U\arrow[r,"\varepsilon_U"']&\mathsf I.
\end{tikzcd}
\]
Tensor the two cones
$(\mathsf I\oplus\mathsf Q_U[1])$ and
$(\mathsf I\oplus\mathsf Q_V[1])$.
Their tensor differential gives the two displayed maps, and the
two composites from $\mathsf Q_U\otimes\mathsf Q_V$ to $\mathsf I$
cancel. The first term has total shift $[2]$.
The final formula follows by applying $Q_V$ to
$Q_U(M)=\RHom_X(U,M)\otimes_k U$.
\end{proof}

\section{Cohomology of positive twist powers}\label{even:sec:positive-cohomology}
The two estimates needed for the shifting numbers concern the lowest and
highest nonzero cohomology sheaves of an iterated twist. We first analyze the lowest
two cohomology sheaves, then compute the highest nonzero degree and a
quotient of the sheaf in that degree.

\subsection{The two lowest degrees}
The following theorem describes a property of the two lowest cohomology
sheaves that we use in Section~\ref{even:sec:positive-dynamics} to obtain
a lower bound for the upper shifting number.

\begin{theorem}\label{even:thm:word}
Let $\mathscr S=\{S_1,\ldots,S_N\}$ be a finite family of pairwise nonisomorphic spherical vector bundles on $X$ such that
\begin{equation}\label{even:eq:ext-one}
\Ext^1(S_p,S_q)=0\qquad(1\le p,q\le N).
\end{equation}
Assume that at least one of the following holds:
\begin{enumerate}
\item[\textup{(i)}] $\operatorname{Pic}(X)=\mathbb ZH$ for an ample divisor $H$;
\item[\textup{(ii)}] the family can be ordered so that
\begin{equation}\label{even:eq:ordering}
\Hom(S_q,S_p)=0,\qquad \Hom(S_p,S_q)\ne0
\qquad(p<q).
\end{equation}
\end{enumerate}
Choose $F\in\mathscr S$, a sequence $A_1,\ldots,A_r\in\mathscr S$ with $A_1\not\simeq F$, and integers $m_1,\ldots,m_r\ge2$. Define
\[
M_0=F,\qquad M_\ell=T_{A_\ell}^{m_\ell}M_{\ell-1}\quad(1\le\ell\le r).
\]
For every $1\le\ell\le r$, let
\[
h:=\inf M_\ell=\min\{j\in\mathbb Z:\HH^j(M_\ell)\ne0\}
\]
be the lowest degree with nonzero cohomology sheaf.
Then, for every $S_q\in\mathscr S$, there are no integers $a>0$, $b\ge0$ such that
\begin{equation}\label{even:eq:forbidden}
\HH^h(M_\ell)\simeq S_q^{\oplus a},\qquad
\HH^{h+1}(M_\ell)\simeq S_q^{\oplus b}.
\end{equation}
\end{theorem}

\begin{proof}
We divide the proof of this theorem into four steps.

\textbf{Step 1. Condition \textup{(i)} implies condition \textup{(ii)}.}

First suppose \textup{(i)} holds. By Mukai's result in \cite[Section 2, p.~10 and footnote 2]{BayerBridgeland}, every spherical vector bundle on a K3 surface of Picard rank one is $\mu_H$-stable. Write
\[
H^2=2d,\qquad
v(S_p)=\operatorname{ch}(S_p)\sqrt{\operatorname{td}_X}
=(r_p,c_pH,s_p),\qquad r_p=\operatorname{rk}(S_p)>0.
\]
We have
\[
2d c_p^2-2r_ps_p=-2,
\qquad s_p=\frac{d c_p^2+1}{r_p}.
\]
Riemann--Roch then gives, for every $p,q$,
\begin{align}\label{even:eq:euler-positive}
\chi(S_p,S_q)
&=-\langle v(S_p),v(S_q)\rangle
=r_ps_q+r_qs_p-2d c_pc_q\notag\\*
&=d r_pr_q\left(\frac{c_p}{r_p}-\frac{c_q}{r_q}\right)^2
+\frac{r_p}{r_q}+\frac{r_q}{r_p}>0.
\end{align}
The slopes $\mu_H(S_p)=c_1(S_p)\cdot H/r_p=2d c_p/r_p$ are pairwise distinct. Indeed, if $p\ne q$ had equal slopes, stability and nonisomorphism would imply
\[
\Hom(S_p,S_q)=\Hom(S_q,S_p)=0.
\]
Together with \eqref{even:eq:ext-one} and Serre duality, this gives
\[
 \Ext^2(S_p,S_q)\simeq\Hom(S_q,S_p)^\vee=0,\qquad
 \chi(S_p,S_q)=0,
\]
contradicting \eqref{even:eq:euler-positive}.
Order the family by increasing slope. For $p<q$, stability and Serre duality give
\[
\Hom(S_q,S_p)=\Ext^2(S_p,S_q)=0,
\qquad
\dim\Hom(S_p,S_q)=\chi(S_p,S_q)>0.
\]
Thus \textup{(i)} implies \textup{(ii)}. For the remainder of the proof,
we therefore assume \textup{(ii)}.

By \eqref{even:eq:ext-one}, \eqref{even:eq:ordering} and Serre duality,
\begin{equation}\label{even:eq:line-hom}
\RHom(S_p,S_q)\simeq
\begin{cases}
\CC^{N_{pq}},&p<q,\\
\CC^{N_{pq}}[-2],&p>q,
\end{cases}
\qquad N_{pq}:=\chi(S_p,S_q)>0\quad(p\ne q).
\end{equation}
For $p=q$, sphericality gives
\[
\RHom(S_p,S_p)\simeq\CC\oplus\CC[-2],\qquad
\chi(S_p,S_p)=2>0.
\]

For any $W\in\Db(X)$, put
\begin{equation}\label{even:eq:nu}
\nu_p(W)=\min\{j:\Ext^j(S_p,W)\ne0\},\qquad
\nu(W)=(\nu_1(W),\ldots,\nu_N(W)),
\end{equation}
with $\min\varnothing=+\infty$ and $+\infty+k=+\infty$ for $k\in\mathbb Z$.
Each $M_\ell$ is nonzero and belongs to the triangulated subcategory generated
by $\mathscr S$, by the twist triangle. Hence at least one $\nu_p(M_\ell)$
is finite: otherwise $\RHom(-,M_\ell)$ would vanish on that subcategory,
including at $M_\ell$ itself.

\textbf{Step 2. Condition~\eqref{even:eq:forbidden} implies $\nu(M_\ell)\in\mathcal V$.}
Define the following set of integer vectors:
\begin{equation}\label{even:eq:sigma}
\mathcal V=\left\{
\bigl(h+2\,\delta_{p>q}\bigr)_{p=1}^N:
h\in\mathbb Z,\quad q\in\{1,\ldots,N\}
\right\}.
\end{equation}
For $x\in\mathcal V$, the first $q$ coordinates equal $h$ and the
remaining coordinates equal $h+2$. When $q=N$, the vector is constant.
Thus
\begin{equation}\label{even:eq:ordered}
p<t\quad\Longrightarrow\quad
0\le x_t-x_p=2\bigl(\delta_{t>q}-\delta_{p>q}\bigr)\le2.
\end{equation}

We claim that \eqref{even:eq:forbidden} would imply
\begin{equation}\label{even:eq:forbidden-profile}
\nu_p(M_\ell)=
\begin{cases}
h,&p\le q,\\
h+2,&p>q,
\end{cases}
\qquad\text{hence }\nu(M_\ell)\in\mathcal V.
\end{equation}
Set $W=M_\ell[h]$ and use the truncation triangles
\begin{equation}\label{even:eq:truncations}
S_q^{\oplus a}\longrightarrow P\longrightarrow S_q^{\oplus b}[-1]\longrightarrow,
\qquad
P\longrightarrow W\longrightarrow R\longrightarrow,
\end{equation}
where $P=\tau_{\le1}W$ and $R=\tau_{\ge2}W$.
For each locally free $S_p$,
\[
\RHom(S_p,R)=\mathbf R\Gamma(X,S_p^\vee\otimes R)\in D^{\ge2}(\CC).
\]
If $p\le q$, the triangles show that
\[
H^0\RHom(S_p,W)\simeq\Hom(S_p,S_q)^{\oplus a}\ne0,
\qquad \RHom(S_p,W)\in D^{\ge0}(\CC).
\]
If $p>q$, formula \eqref{even:eq:line-hom} gives
\[
\RHom(S_p,P)\in D^{\ge2}(\CC),\qquad
H^2\RHom(S_p,P)\simeq\CC^{aN_{pq}}.
\]
The second triangle in \eqref{even:eq:truncations} therefore gives
\begin{equation}\label{even:eq:nonzero-degree-two}
0\longrightarrow\CC^{aN_{pq}}\longrightarrow H^2\RHom(S_p,W),
\qquad \RHom(S_p,W)\in D^{\ge2}(\CC).
\end{equation}
This proves \eqref{even:eq:forbidden-profile}.

\textbf{Step 3. If $\nu(W)\notin\mathcal V$, then $\nu(T_{S_t}^{m}W)\notin\mathcal V$ for $m\ge2$.}
We prove the following slightly more precise implication. Fix $S_t\in\mathscr S$ and an integer $n\ge2$, and consider $T_{S_t}^{n}$. For an input $W\in\Db(X)$, write $h_p=\nu_p(W)$, so $\nu(W)=(h_1,\ldots,h_N)$. Then
\begin{equation}\label{even:eq:transition}
\nu(W)\ne
\bigl(h_t+2\,\delta_{p>t}\bigr)_{p=1}^N
\quad\Longrightarrow\quad
\nu(T_{S_t}^{n}W)\notin\mathcal V.
\end{equation}
If $h_t=+\infty$, then $\RHom(S_t,W)=0$, so the twist triangle gives
$T_{S_t}^nW\simeq W$. Its $t$-th coordinate is infinite, hence its
degree vector lies outside $\mathcal V$. We may therefore assume $h_t$ is finite.

Since $T_{S_t}^{-r}S_t\simeq S_t[r]$, invariance of derived Hom under an equivalence gives
\begin{equation}\label{even:eq:centre-shift}
\begin{aligned}
\RHom(S_t,T_{S_t}^{r}W)
&\simeq\RHom(T_{S_t}^{-r}S_t,W)
\simeq\RHom(S_t,W)[-r],
\\
\nu_t(T_{S_t}^{n}W)&=h_t+n.
\end{aligned}
\end{equation}
By the hypothesis in \eqref{even:eq:transition}, there is $p\ne t$ with
\[
h_p\ne h_t+2\delta_{p>t}.
\]
Put $u=h_t+2\delta_{p>t}$, $C=\RHom(S_t,W)$ and
\[
D^{(r)}=\RHom(S_p,T_{S_t}^{r}W),\qquad
Q=C\otimes_{\CC}\RHom(S_p,S_t).
\]
By \eqref{even:eq:line-hom}, $Q$ has lowest nonzero cohomology in degree $u$. Applying $\RHom(S_p,-)$ to the successive twist triangles and using \eqref{even:eq:centre-shift} yields
\begin{equation}\label{even:eq:successive}
Q[-r]\longrightarrow D^{(r)}\longrightarrow D^{(r+1)}\longrightarrow
\qquad(r\ge0).
\end{equation}

For $r=0$, the long exact sequence determines the lowest degree whenever $h_p\ne u$:
\begin{equation}\label{even:eq:first-degree}
\inf D^{(1)}=
\begin{cases}
h_p,&h_p<u,\\
u-1,&h_p>u.
\end{cases}
\end{equation}
In the first case $D^{(1)}\in D^{\ge h_p}$ and
\[
0\longrightarrow H^{h_p}(D^{(0)})\longrightarrow H^{h_p}(D^{(1)}).
\]
In the second case $D^{(0)}\in D^{\ge u+1}$, so
\[
D^{(1)}\in D^{\ge u-1},\qquad
H^{u-1}(D^{(1)})\simeq H^u(Q)\ne0.
\]
These statements prove \eqref{even:eq:first-degree}.

Let $v=\min\{h_p,u-1\}$. Then $v\le u-1$. For every $r\ge1$,
\[
Q[-r]\in D^{\ge u+r}\subset D^{\ge v+2}.
\]
Thus \eqref{even:eq:successive} preserves the lowest nonzero cohomology of $D^{(1)}$ at every subsequent step. In particular,
\begin{equation}\label{even:eq:witness}
\nu_p(T_{S_t}^{n}W)=v\le h_t+2\delta_{p>t}-1.
\end{equation}
Combining \eqref{even:eq:centre-shift} and \eqref{even:eq:witness}, we obtain the two alternatives
\begin{align}
p<t&\quad\Longrightarrow\quad
\nu_t(T_{S_t}^{n}W)-\nu_p(T_{S_t}^{n}W)\ge n+1\ge3,
\label{even:eq:left-witness}\\
p>t&\quad\Longrightarrow\quad
\nu_p(T_{S_t}^{n}W)\le h_t+1<h_t+n=\nu_t(T_{S_t}^{n}W).
\label{even:eq:right-witness}
\end{align}
Suppose, for a contradiction, that $x:=\nu(T_{S_t}^{n}W)\in\mathcal V$. By \eqref{even:eq:ordered}, we would have $x_t-x_p\le2$ if $p<t$, and $x_t\le x_p$ if $t<p$. These contradict \eqref{even:eq:left-witness} and \eqref{even:eq:right-witness}, respectively. This is where we use $n\ge2$. For $n=1$, the estimates would allow $x_t-x_p=2$ in the first case and $x_t=x_p$ in the second. Hence for $n\ge2$ we have $\nu(T_{S_t}^{n}W)\notin\mathcal V$, proving \eqref{even:eq:transition}.

In particular, \eqref{even:eq:transition} gives
\begin{equation}\label{even:eq:invariant}
\nu(W)\notin\mathcal V
\quad\Longrightarrow\quad
\nu(T_{S_t}^{m}W)\notin\mathcal V
\qquad(m\ge2).
\end{equation}
For finite $h_t$, the vector excluded on the left of \eqref{even:eq:transition}
belongs to $\mathcal V$. For $h_t=+\infty$, the twist fixes $W$.

\textbf{Step 4. We now finish the proof of the theorem.}
Write $F=S_f$ and $A_1=S_t$, where $t\ne f$. Formula \eqref{even:eq:line-hom} gives
\[
\nu_p(F)=2\,\delta_{p>f}.
\]
The vectors $\nu(F)$ and $(\nu_t(F)+2\,\delta_{p>t})_p$ differ at $p=f$. In either order of $f$ and $t$,
\[
\nu_f(F)=0\ne2=\nu_t(F)+2\delta_{f>t}
\]
(the two terms on the right are $2+0$ if $f<t$ and $0+2$ if $f>t$). By \eqref{even:eq:transition}, $\nu(M_1)\notin\mathcal V$. Applying \eqref{even:eq:invariant} successively to the remaining powers $T_{A_\ell}^{m_\ell}$ gives
\[
\nu(M_\ell)\notin\mathcal V\qquad(1\le\ell\le r).
\]
By \eqref{even:eq:forbidden-profile}, the two cohomology sheaves in \eqref{even:eq:forbidden} cannot occur. This proves Theorem~\ref{even:thm:word}.\end{proof}

\begin{corollary}\label{even:cor:cyclic}
Let $X$ and $\mathscr S$ satisfy the hypotheses of Theorem~\ref{even:thm:word}. Let
\[
T=T_{E_1}^{m_1}\circ\cdots\circ T_{E_n}^{m_n},\qquad
m_i\ge2,\qquad E_i\in\mathscr S,
\]
and choose $F\in\mathscr S$ with $F\ne E_n$. Set $E_0=E_n$ and
\[
V_{j,s}=T_{E_j}^{m_j}\circ\cdots\circ T_{E_n}^{m_n}(T^sF),\qquad
a_{j,s}=\inf V_{j,s}
\]
for $1\le j\le n$, $s\ge0$. Then
\[
\HH^{a_{j,s}}(V_{j,s})\simeq E_{j-1}^{\oplus a},\qquad
\HH^{a_{j,s}+1}(V_{j,s})\simeq E_{j-1}^{\oplus b}
\]
cannot hold with $a>0$, $b\ge0$.
\end{corollary}

\begin{proof}
To obtain $V_{j,s}$ from $F$, apply the twist powers
\[
T_{E_n}^{m_n},T_{E_{n-1}}^{m_{n-1}},\ldots,T_{E_1}^{m_1}
\]
in this order $s$ times, followed by $T_{E_n}^{m_n},\ldots,T_{E_j}^{m_j}$. There are $ns+n-j+1$ powers, each with exponent at least two. The first is $T_{E_n}^{m_n}$, with $E_n\ne F$. Apply Theorem~\ref{even:thm:word} with $S_q=E_{j-1}$.
\end{proof}

\subsection{The highest degree and an entropy bound}
To study the highest nonzero cohomology sheaf, we use the bimodules
$\mathsf Q_E$, $\mathsf K_E$ and the functors $Q_E$ from
\cref{sec:twisted-complex-prelim}, over $k=\CC$.
The expansion in \cref{prop:dg-two-twists} extends to a finite word
as follows.

\begin{lemma}[Expansion of a finite twist word]
\label{lem:dg-word-expansion}
Let $S_1,\ldots,S_\ell$ be spherical objects, listed in the order of
application, and put $\Phi=T_{S_\ell}\circ\cdots\circ T_{S_1}$.
The bimodule corresponding to $\Phi$ is
\[
 \mathsf K_{\Phi}=\mathsf K_{S_1}\otimes_{\mathcal C}^{\mathbf L}
 \cdots\otimes_{\mathcal C}^{\mathbf L}\mathsf K_{S_\ell}.
\]
The tensor product of these bimodules $\mathsf K_{S_i}$ expands as a twisted complex.
For any subset $J=\{i_1<\cdots<i_q\}\subseteq\{1,\ldots,\ell\}$,
the corresponding term is
\[
 \mathsf Q_{S_{i_1}}\otimes_{\mathcal C}^{\mathbf L}\cdots
 \otimes_{\mathcal C}^{\mathbf L}\mathsf Q_{S_{i_q}}[q].
\]
The empty tensor product is $\mathsf I$. For $q>0$, this term acts on $M$ as
\[
 \left(\RHom_X(S_{i_1},M)\otimes_k
 \bigotimes_{a=1}^{q-1}\RHom_X(S_{i_{a+1}},S_{i_a})
 \otimes_k S_{i_q}\right)[q].
\]
For $J=\varnothing$, the corresponding term on $M$ is $M$.
Let $R_M$ be the totalization over proper subsets, and put
$P_M=Q_{S_\ell}\cdots Q_{S_1}(M)$. Then
\[
 R_M\longrightarrow\Phi(M)\longrightarrow P_M[\ell]
 \longrightarrow R_M[1]
\]
is a distinguished triangle. The object $R_M$ has a finite
filtration whose quotients are the shifted proper-subset terms.
\end{lemma}

\begin{proof}
Expand the tensor product of the $\ell$ evaluation cones. In the $i$-th
factor, choose $\mathsf Q_{S_i}[1]$ if $i\in J$ and $\mathsf I$ otherwise.
Each $i\in J$ contributes a shift $[1]$, so the resulting term has shift $[|J|]$.

For $J=\varnothing$, all factors are $\mathsf I$, so the corresponding
term on $M$ is $M$. Each term has its own differential as a complex.
The remaining components of the total differential come from the
evaluation maps $\varepsilon_{S_i}:\mathsf Q_{S_i}\to\mathsf I$.
For $i_a\in J$, the corresponding map before the shifts is
\[
\bigotimes_{b=1}^{q}\mathsf Q_{S_{i_b}}
\xrightarrow{\ \id\otimes\cdots\otimes\varepsilon_{S_{i_a}}
       \otimes\cdots\otimes\id\ }
 \left(\bigotimes_{b<a}\mathsf Q_{S_{i_b}}\right)
 \otimes\mathsf I\otimes
 \left(\bigotimes_{b>a}\mathsf Q_{S_{i_b}}\right)
\simeq\bigotimes_{\substack{1\le b\le q\\b\ne a}}
 \mathsf Q_{S_{i_b}}.
\]
Here all tensor products are derived over $\mathcal C$, in increasing
index order. With the shifts $[q]$ and $[q-1]$,
this gives a degree-one component from the term indexed by $J$ to
the term indexed by $J\setminus\{i_a\}$. Its sign is inherited from
the differential of the tensor product of the cone complexes:
\[
 d(a\otimes b)=d(a)\otimes b+(-1)^{|a|}a\otimes d(b)
 \qquad(a,b\text{ homogeneous}).
\]

Evaluation decreases the number of selected factors,
so the proper-subset terms form a dg submodule. The quotient is precisely
the term $P_M[\ell]$. Filtering by the number of selected factors
gives the stated filtration. The formula on $M$ follows by iterating
$Q_S(M)=\RHom_X(S,M)\otimes_k S$.
\end{proof}

Keep the hypotheses of Theorem~\ref{even:thm:word}, and order $\mathscr S$ as in \eqref{even:eq:ordering}. For $U,V\in\mathscr S$, define
\begin{equation}\label{even:eq:lambda}
\lambda(U,V):=\max\{j:\Ext^j(U,V)\ne0\},
\qquad
\lambda(S_p,S_q)=
\begin{cases}0,&p<q,\\2,&p\ge q.\end{cases}
\end{equation}
In particular, $\lambda(U,U)=2$. 

For a product $\Phi=T_{E_1}^{m_1}\circ\cdots\circ T_{E_n}^{m_n}$ with $m_i\ge2$, we use \cref{lem:dg-word-expansion} to compute the highest
degree in which $\Phi(E_n)$ has nonzero cohomology. We show that the cohomology
sheaf in this degree surjects onto an explicit direct sum of copies of $E_1$,
and that this map is an isomorphism when every $m_i\ge3$.

\begin{proposition}\label{even:prop:highest}
Let $E_1,\ldots,E_n\in\mathscr S$, $n\ge1$, and let $m_1,\ldots,m_n$ be integers at least two. Put
\[
\ell=\sum_{i=1}^n m_i,\qquad
\Phi=T_{E_1}^{m_1}\circ\cdots\circ T_{E_n}^{m_n}.
\]
For $1\le i<n$, set
\[
\lambda_i=\lambda(E_i,E_{i+1}),\qquad
c_i=\dim_{\CC}\Ext^{\lambda_i}(E_i,E_{i+1}),
\]
and define
\begin{equation}\label{even:eq:highest-degree}
D=2+\sum_{i=1}^n(m_i-2)+\sum_{i=1}^{n-1}\lambda_i,
\qquad c=\prod_{i=1}^{n-1}c_i>0.
\end{equation}
For $n=1$, the empty sum and product are $0$ and $1$, respectively. Then
\begin{equation}\label{even:eq:highest-conclusion}
\sup\Phi(E_n)=D,\qquad
\HH^D(\Phi(E_n))\twoheadrightarrow E_1^{\oplus c}.
\end{equation}
The displayed surjection is induced by a morphism
$\Phi(E_n)\longrightarrow E_1^{\oplus c}[-D]$.
If every $m_i\ge3$, this surjection is an isomorphism.
\end{proposition}

\begin{proof}
\textbf{Step 1. Expand the twist kernels as a twisted complex.}
Use the evaluation bimodules $\mathsf Q_E$, the cone bimodules
$\mathsf K_E$, and the functors $Q_E$ from
\cref{lem:dg-word-expansion}.
For $\ell$ factors, choose homotopically flat dg models and expand
\begin{equation}\label{even:eq:word-kernel}
\mathsf K_{\Phi}=
\mathsf K_{E_n}^{\otimes_{\mathcal C}^{\mathbf L}m_n}
\otimes_{\mathcal C}^{\mathbf L}\cdots
\otimes_{\mathcal C}^{\mathbf L}
\mathsf K_{E_1}^{\otimes_{\mathcal C}^{\mathbf L}m_1}.
\end{equation}
Since $\mathsf K_E=\Cone(\mathsf Q_E\to\mathsf I)$, its underlying
graded bimodule is $\mathsf I\oplus\mathsf Q_E[1]$. Thus each of the
$\ell$ factors contributes either $\mathsf I$ or $\mathsf Q_E[1]$.
Suppose the summand $\mathsf Q_E[1]$ is chosen in $q$ factors, corresponding to
$E_{i_1},\ldots,E_{i_q}$ in their tensor order (with repetitions allowed).
Their shifts add:
\[
 \mathsf Q_{E_{i_1}}[1]\otimes_{\mathcal C}^{\mathbf L}\cdots
 \otimes_{\mathcal C}^{\mathbf L}\mathsf Q_{E_{i_q}}[1]
 \simeq
 \left(\mathsf Q_{E_{i_1}}\otimes_{\mathcal C}^{\mathbf L}\cdots
 \otimes_{\mathcal C}^{\mathbf L}\mathsf Q_{E_{i_q}}\right)[q].
\]
Hence this term has shift $[q]$. Besides the internal differentials,
the differential consists of evaluation maps that replace one selected
$\mathsf Q$ by $\mathsf I$, with the usual tensor-product signs.

Consequently, the terms with $q<\ell$ form a subcomplex. After applying the bimodules to $E_n$, denote its totalization by $R$, and set
\[
P=Q_{E_1}^{m_1}\circ\cdots\circ Q_{E_n}^{m_n}(E_n).
\]
Projection to the remaining term gives a distinguished triangle
\begin{equation}\label{even:eq:corner-triangle}
R\longrightarrow\Phi(E_n)\longrightarrow P[\ell]\longrightarrow R[1].
\end{equation}
Filtering $R$ by $q$ gives a finite filtration whose successive quotients are direct sums of the shifted terms indexed by proper subsets.

\textbf{Step 2. Compute the highest cohomology sheaf of $P[\ell]$.}
Put
\[
R_i=\RHom(E_i,E_i)\simeq\CC\oplus\CC[-2],\qquad
W_i=\RHom(E_i,E_{i+1}).
\]
Iterating the definition of $Q_E$ gives
\begin{equation}\label{even:eq:corner-expansion}
P\simeq E_1\otimes_{\CC}
\left(\bigotimes_{i=1}^n R_i^{\otimes(m_i-1)}\right)
\otimes_{\CC}
\left(\bigotimes_{i=1}^{n-1}W_i\right)
\otimes_{\CC}R_n.
\end{equation}
The last factor $R_n$ comes from $\RHom(E_n,E_n)$ in the first evaluation on the input $E_n$. All remaining factors are bounded complexes of finite-dimensional vector spaces, so $P$ can be represented by a bounded complex whose terms are finite direct sums of $E_1$.

For nonzero bounded complexes of vector spaces $A,B$, the K\"unneth formula gives
\[
\begin{aligned}
\sup(A\otimes_{\CC}B)&=\sup A+\sup B,\\
H^{\sup A+\sup B}(A\otimes_{\CC}B)
&\simeq H^{\sup A}(A)\otimes_{\CC}H^{\sup B}(B).
\end{aligned}
\]
Since $H^2(R_i)\simeq\CC$ and
$\dim H^{\lambda_i}(W_i)=c_i$, equation~\eqref{even:eq:corner-expansion} yields
\begin{align}\label{even:eq:corner-top}
\sup P[\ell]
&=2\sum_{i=1}^n(m_i-1)+\sum_{i=1}^{n-1}\lambda_i+2-\ell=D,\notag\\
\HH^D(P[\ell])&\simeq E_1^{\oplus c}\ne0.
\end{align}

\textbf{Step 3. Bound the remaining terms and obtain the quotient.}
Equation~\eqref{even:eq:lambda} implies
\begin{equation}\label{even:eq:lambda-triangle}
\lambda(U,W)\le\lambda(U,V)+\lambda(V,W)
\qquad(U,V,W\in\mathscr S).
\end{equation}
Indeed, the only nontrivial case is $U=S_p$, $W=S_q$ with $p\ge q$. For $V=S_t$, at least one of $p\ge t$ and $t\ge q$ holds, so at least one term on the right is $2$.

Fix a term indexed by a nonempty subset. Among the $m_i$ copies of $\mathsf K_{E_i}$, let $b_i$ count those in which $\mathsf Q_{E_i}[1]$ is chosen, so $0\le b_i\le m_i$. Suppose the nonzero $b_i$ have indices $i_1<\cdots<i_t$. After action on $E_n$, the shifted term is
\[
U_{\mathbf b}=
Q_{E_{i_1}}^{b_{i_1}}\circ\cdots\circ
Q_{E_{i_t}}^{b_{i_t}}(E_n)
\left[\sum_i b_i\right].
\]
Different terms with the same counts may occur; the following computation applies to each. Expanding as in \eqref{even:eq:corner-expansion} gives
\begin{equation}\label{even:eq:vertex-degree}
\sup U_{\mathbf b}=
\sum_{a=1}^t(b_{i_a}-2)
+\sum_{a=1}^{t-1}\lambda(E_{i_a},E_{i_{a+1}})
+\lambda(E_{i_t},E_n).
\end{equation}
For each $i$ with $b_i>0$, the power $Q_{E_i}^{b_i}$ contributes $b_i-1$ self-Hom factors of highest degree $2$, and the shift $[b_i]$ subtracts $b_i$ from the highest degree.

Extend the sequence $E_1,\ldots,E_n$ by setting $E_{n+1}=E_n$. Applying \eqref{even:eq:lambda-triangle} along each skipped segment of that sequence gives
\begin{align}\label{even:eq:vertex-path-bound}
&\sum_{a=1}^{t-1}\lambda(E_{i_a},E_{i_{a+1}})
+\lambda(E_{i_t},E_n)\notag\\
&\hspace{2em}\le\sum_{j=i_1}^{n-1}\lambda(E_j,E_{j+1})+2
\le\sum_{j=1}^{n-1}\lambda_j+2.
\end{align}
The final $2$ is $\lambda(E_n,E_{n+1})$. Also,
\begin{equation}\label{even:eq:vertex-block-bound}
\sum_{i=1}^n(m_i-2)-\sum_{i:b_i>0}(b_i-2)
=\sum_{i:b_i>0}(m_i-b_i)+\sum_{i:b_i=0}(m_i-2)\ge0,
\end{equation}
because $m_i\ge2$. Combining \eqref{even:eq:vertex-degree}--\eqref{even:eq:vertex-block-bound} proves
\[
\sup U_{\mathbf b}\le D.
\]
The term indexed by the empty subset is $E_n$ in degree zero and satisfies the same bound, since $D\ge2$. The finite filtration of $R$ from Step~1 now gives
\begin{equation}\label{even:eq:proper-vertices-bound}
R\in D^{\le D}(X).
\end{equation}
Indeed, every filtration quotient lies in $D^{\le D}(X)$, and the cohomology sequence of each filtration triangle preserves this bound.

Combining this bound with \eqref{even:eq:corner-top} and the triangle \eqref{even:eq:corner-triangle} gives
\[
\Phi(E_n)\in D^{\le D}(X)
\]
and the exact sequence
\begin{equation}\label{even:eq:corner-surjection}
\HH^D(R)\longrightarrow\HH^D(\Phi(E_n))
\longrightarrow\underbrace{\HH^D(P[\ell])}_{\simeq E_1^{\oplus c}}
\longrightarrow\underbrace{\HH^{D+1}(R)}_{=0}.
\end{equation}
Since $c>0$, this proves both assertions of \eqref{even:eq:highest-conclusion}. The required morphism in the derived category is the composition of the projection in \eqref{even:eq:corner-triangle} with standard truncation:
\[
\Phi(E_n)\longrightarrow P[\ell]
\longrightarrow\HH^D(P[\ell])[-D]
\simeq E_1^{\oplus c}[-D].
\]

Finally, assume all $m_i\ge3$. For a term indexed by a nonempty proper subset, with count vector $\mathbf b\ne(m_1,\ldots,m_n)$, choose $i$ with $b_i<m_i$. Its contribution to the right side of \eqref{even:eq:vertex-block-bound} is $m_i-b_i\ge1$ if $b_i>0$, and $m_i-2\ge1$ if $b_i=0$. Thus every term indexed by a nonempty proper subset has highest degree at most $D-1$; the term indexed by the empty subset does too. Hence $R\in D^{\le D-1}(X)$, and \eqref{even:eq:corner-surjection} identifies
\[
\HH^D(\Phi(E_n))\simeq E_1^{\oplus c}.
\]
\end{proof}

For $n=1$, the conclusion reduces to
$T_{E_1}^{m_1}(E_1)\simeq E_1[-m_1]$, with $D=m_1$ and $c=1$.

Applying Proposition~\ref{even:prop:highest} to the iterates $\Phi^s$ gives
a lower bound for the categorical entropy of $\Phi$ by estimating the rank
of the highest nonzero cohomology sheaf of $\Phi^s(E_n)$.

\begin{corollary}\label{even:cor:entropy-bound}
Under the hypotheses and notation of Proposition~\ref{even:prop:highest},
set $E_{n+1}=E_1$ and put
\[
 \lambda_i=\lambda(E_i,E_{i+1}),\quad
 c_i=\dim_{\CC}\Ext^{\lambda_i}(E_i,E_{i+1})
 \quad(1\le i\le n),\quad
 C_\Phi=\prod_{i=1}^n c_i.
\]
Then
\begin{equation}\label{even:eq:positive-entropy-bound}
 h_{\mathrm{cat}}(\Phi)\ge\log C_\Phi.
\end{equation}
\end{corollary}

\begin{proof}
For each $s\ge1$, apply Proposition~\ref{even:prop:highest} to the word
for $\Phi^s$.
Each transition $E_i\to E_{i+1}$ with $i<n$ occurs $s$ times,
and $E_n\to E_1$ occurs $s-1$ times. Thus, for
\[
 d_s=2+s\sum_{i=1}^n(m_i-2)
       +s\sum_{i=1}^n\lambda_i-\lambda_n,
\]
we have
\begin{equation}\label{even:eq:iterated-top}
 \sup\Phi^s(E_n)=d_s,\qquad
 \HH^{d_s}(\Phi^sE_n)\twoheadrightarrow
 E_1^{\oplus (\prod_{i<n}c_i)^s c_n^{s-1}}
 =E_1^{\oplus C_\Phi^s/c_n}.
\end{equation}
Choose a split generator $G_0$ and put $G=G_0\oplus E_n$.
Let $\eta=\operatorname{Spec}\CC(X)$ be the generic point of $X$, and define
\[
r_\eta(M)=\sum_j\dim_{\CC(X)}H^j(M|_\eta)
=\sum_j\operatorname{rk}\HH^j(M).
\]
Restriction to $\eta$ is exact. The cohomology sequence of a triangle therefore gives
\[
r_\eta(M[b])=r_\eta(M),\qquad
r_\eta(M\oplus N)=r_\eta(M)+r_\eta(N),
\]
\[
A\longrightarrow B\longrightarrow C\longrightarrow
\quad\Longrightarrow\quad r_\eta(B)\le r_\eta(A)+r_\eta(C).
\]
For a tower of length $\ell$ in Definition~\ref{p3:2.4}, induction gives
\[
r_\eta(M)\le r_\eta(M\oplus M')=r_\eta(F_\ell)
\le\ell\,r_\eta(G).
\]
Taking the infimum over all such towers yields
\begin{equation}\label{even:eq:generic-rank-complexity}
\delta_0(G,M)\ge\frac{r_\eta(M)}{r_\eta(G)}.
\end{equation}
The quotient in \eqref{even:eq:iterated-top}, together with the fact that $\Phi^sE_n$ is a direct summand of $\Phi^sG$, gives
\[
r_\eta(\Phi^sG)\ge r_\eta(\Phi^sE_n)
\ge\operatorname{rk}\HH^{d_s}(\Phi^sE_n)
\ge\operatorname{rk}(E_1)\frac{C_\Phi^s}{c_n}.
\]
Combining with \eqref{even:eq:generic-rank-complexity}, we obtain
\[
\delta_0(G,\Phi^sG)
\ge\frac{\operatorname{rk}(E_1)}{c_n\,r_\eta(G)}\,C_\Phi^s,
\qquad h_{\mathrm{cat}}(\Phi)\ge\log C_\Phi.
\]
\end{proof}

Assume in addition that
\[
 \chi(S_p,S_q)>1\qquad(p\ne q).
\]
For a nonempty word with all exponents at least two,
Corollary~\ref{even:cor:entropy-bound} gives positive categorical entropy
whenever the word involves two distinct spherical bundles. A power of a
single twist has categorical entropy zero and polynomial categorical entropy
one. The inequality on $\chi$ holds in Picard rank one by
\eqref{even:eq:euler-positive}, and for the ample line-bundle examples
below. If $E_i\ne E_{i+1}$, then by \eqref{even:eq:line-hom} the only
nonzero Ext group from $E_i$ to $E_{i+1}$ is in degree $\lambda_i\in\{0,2\}$,
so $c_i=\dim_{\CC}\Ext^{\lambda_i}(E_i,E_{i+1})=\chi(E_i,E_{i+1})>1$.
When $E_i=E_{i+1}$, we have $c_i=1$.
If the word contains at least two distinct spherical objects, then
$E_i\ne E_{i+1}$ for some $i$, so
\[
 C_\Phi>1,\qquad h_{\mathrm{cat}}(\Phi)\ge\log C_\Phi>0.
\]
If all its factors use the same spherical bundle $S$, then
$\Phi=T_S^m$ for some $m\ge2$. By \cite[Corollary~3.7, Theorem~1.2(ii),
and the proof of Proposition~3.12(iii)]{Fan} and Proposition~\ref{p3:2.11},
\[
 h_{\mathrm{cat}}(\Phi)=0,\qquad \hpol(\Phi)=1.
\]

\subsection{Some examples}\label{even:subsec:line-bundles}
We take the following ordered collections of spherical bundles from
\cite[\S\S7.1--7.5]{NVdB}, using the underlying vector bundles of the
mutated collections in degrees $10$ and $22$.
\[
\begin{array}{c@{\qquad}l}
 H^2 & (S_1,\ldots,S_N) \\ \hline
 2  & (\OO_X,\OO_X(H),\OO_X(2H)) \\
 4  & (\OO_X,\OO_X(H),\OO_X(2H),\OO_X(3H)) \\
 6  & (\OO_X,\Sigma^\vee|_X,\OO_X(H),\OO_X(2H)) \\
 10 & (\mathcal U_2|_X,\OO_X,\mathcal U_2^\vee|_X,\OO_X(H)) \\
 22 & (\mathcal U_3|_X,\OO_X,\mathcal U_3^\vee|_X,\mathcal E^\vee|_X)
\end{array}
\]
In degree $2$, $H$ is the pullback of the line class under the double
cover $X\to\PP^2$. In degree $4$, $H$ is the hyperplane class on a
smooth quartic $X\subset\PP^3$. In degrees $6$, $10$ and $22$, $X$ is a
smooth anticanonical divisor in $V=Q^3,V_5,V_{22}$, respectively, and
$H$ is the restriction of the ample generator of $\operatorname{Pic}(V)$.
Here $\Sigma$ is the spinor bundle on $Q^3$ of \cite[\S7.2]{NVdB},
$\mathcal U_2$ and $\mathcal U_3$ are the universal subbundles from
$\Gr(2,5)$ and $\Gr(3,7)$, respectively, and $\mathcal E$ is the rank-two
bundle on $V_{22}$ of \cite[\S7.4]{NVdB}.

The first two rows belong to the more general family of line bundles $L_p=\OO_X(d_pH)$ with
$d_1<\cdots<d_N$ and $H$ ample on any complex projective K3 surface.
Each $L_p$ is spherical since $\Ext^k(L_p,L_p)=H^k(X,\OO_X)$.
For $p<q$, put $d=d_q-d_p$. Kodaira vanishing, Serre duality and
Riemann--Roch give
\[
\begin{gathered}
 \Ext^1(L_p,L_q)=\Ext^1(L_q,L_p)=0,\qquad \Hom(L_q,L_p)=0,\\
 \dim\Hom(L_p,L_q)=2+\frac{d^2H^2}{2}>0.
\end{gathered}
\]

For the last three rows, write $S_i=F_i|_X$ for the restrictions of the
exceptional bundles on $V$. The restrictions $S_i$ are spherical by
\cite[Proposition~3.15]{ST}. For $i<j$, restriction identifies
$\Ext_X^k(S_i,S_j)$ with $\Ext_V^k(F_i,F_j)$ by \cite[Lemma~3.14]{NVdB}.
The latter group vanishes for $k\ne0$ because the collection of bundles
is strong \cite[Corollary~8.7]{NVdB}.
Each $c_1(S_i)$ is a multiple of $H$, so the Riemann--Roch
calculation in \eqref{even:eq:euler-positive} gives
$\dim\Hom(S_i,S_j)=\chi(S_i,S_j)>0$. Serre duality gives
$\Hom(S_j,S_i)=\Ext^1(S_j,S_i)=0$. Thus all five collections satisfy
condition~\textup{(ii)} of Theorem~\ref{even:thm:word}, without any
assumption on the Picard rank of $X$.

\textbf{Why $\Ext^1$-vanishing alone is insufficient in arbitrary Picard rank.}
Suppose a smooth quartic K3 surface contains two disjoint lines $C_1,C_2$, and set $D=C_1-C_2$. Such a surface exists: on
\[
X=\{x_0^4+x_1^4+x_2^4+x_3^4=0\}\subset\mathbb P^3,
\qquad \zeta^4=-1,
\]
one can take
\[
C_1=\{x_0=\zeta x_1,\ x_2=\zeta x_3\},\qquad
C_2=\{x_0=-\zeta x_1,\ x_2=-\zeta x_3\}.
\]
The simultaneous equations for their intersection force all four coordinates to vanish, so they are disjoint. Adjunction and $H\cdot C_i=1$ give
\[
D^2=-4,\qquad H\cdot D=0.
\]
Neither $D$ nor $-D$ is effective: each is nonzero, and every nonzero effective divisor has positive intersection with the ample class $H$. Therefore
\[
H^0(X,\OO_X(\pm D))=H^2(X,\OO_X(\pm D))=0,
\qquad \chi(\OO_X(\pm D))=2+\frac{D^2}{2}=0,
\]
and hence $H^1(X,\OO_X(\pm D))=0$ as well. The spherical line bundles
$E=\OO_X$ and $F=\OO_X(D)$ consequently satisfy
\[
\RHom(E,F)=\RHom(F,E)=0,
\qquad T_E^mF\simeq F\quad(m\in\mathbb Z).
\]
Their pairwise $\Ext^1$ groups vanish, but the lowest adjacent cohomology sheaves of $T_E^mF$ are $(F,0)$. Thus pairwise $\Ext^1$-vanishing alone does not imply the conclusion of Theorem~\ref{even:thm:word}. In Picard rank one, Step~1 supplies the required nonzero, ordered Hom groups automatically; in higher Picard rank, they remain substantive hypotheses.

\section{Shifting numbers of positive twist powers}\label{even:sec:positive-dynamics}
We apply the cohomology estimates of
Section~\ref{even:sec:positive-cohomology} to the iterates $\Phi^s$.
The highest degree gives an exact formula for $\tau^-(\Phi)$, while
the two lowest cohomology sheaves give a bound for $\tau^+(\Phi)$.
For a spherical object $S$ on a K3 surface, we have
\[
 \tau^+(T_S^m)=0,\qquad \tau^-(T_S^m)=-m\qquad(m>0);
\]
see \cite[Corollary~3.7 and the proof of Corollary~3.8]{Fan}.

By \eqref{even:eq:lambda}, the highest degree $j$ with
$\Ext^j(S_p,S_q)\ne0$ is $0$ if $p<q$ and $2$ if $p\ge q$.
The formula for $\tau^-(\Phi)$ in Theorem~\ref{even:thm:dynamics}
sums these degrees over consecutive pairs of bundles in the word,
including the pair formed by the last bundle and the first.

\textbf{Cyclic reduction, ascents and descents.}
Fix an ordered family $\mathscr S=(S_1,\ldots,S_N)$ and a word
\[
\Phi=T_{S_{p_1}}^{m_1}\circ\cdots\circ T_{S_{p_n}}^{m_n},
\qquad 1\le p_i\le N,\quad m_i\in\mathbb Z\setminus\{0\}.
\]
Each power $T_{S_{p_i}}^{m_i}$ is called a block. We call the word
\emph{reduced} if $p_i\ne p_{i+1}$ for $1\le i<n$; adjacent powers of the same twist
can be combined by adding their exponents, and
a block with exponent zero is deleted. For $n\ge2$, the word is
\emph{cyclically reduced} if it is reduced and $p_n\ne p_1$.
Equivalently, setting $p_{n+1}=p_1$, this means
\[
p_i\ne p_{i+1}\qquad(1\le i\le n).
\]
Thus consecutive indices remain distinct when copies of the word are
concatenated.

For distinct bundles $S_p,S_q$, the direction of the nonzero Hom group
uniquely determines their order by \eqref{even:eq:ordering}.
For any displayed word, compare consecutive indices cyclically, including
the pair $(p_n,p_1)$. We call the transition from $p_i$ to $p_{i+1}$
a \emph{cyclic ascent} if $p_i<p_{i+1}$ and a \emph{cyclic descent}
if $p_i>p_{i+1}$. These comparisons use the displayed left-to-right
order; the functors act in the reverse order. Define
\[
u_\Phi:=\#\{1\le i\le n:p_i<p_{i+1}\},\qquad
d_\Phi:=\#\{1\le i\le n:p_i>p_{i+1}\}.
\]
An equality $p_i=p_{i+1}$ contributes to neither count. In particular,
both counts are zero for a one-block word. If $n\ge2$ and the word is
cyclically reduced, then
\[
u_\Phi+d_\Phi=n,\qquad u_\Phi\ge1,\qquad d_\Phi\ge1,
\]
since a cyclic sequence cannot be strictly increasing or strictly decreasing
at every transition. For example, the index sequence $(1,3,2)$ has
one cyclic ascent, $1<3$, and two cyclic descents, $3>2$ and $2>1$.

Now, we can prove the main theorem of this paper.

\begin{theorem}\label{even:thm:dynamics}Let $\mathscr S=\{S_1,\ldots,S_N\}$, with $N=|\mathscr S|$, satisfy the hypotheses of Theorem~\ref{even:thm:word}, and use its ordering from \eqref{even:eq:ordering}. Let
\[
\Phi=T_{E_1}^{m_1}\circ\cdots\circ T_{E_n}^{m_n},
\qquad E_i=S_{p_i},\quad 1\le p_i\le N,\quad m_i\ge2.
\]
Put $p_{n+1}=p_1$ and $E_{n+1}=E_1$, let $\lambda_i=\lambda(E_i,E_{i+1})$ as in
\eqref{even:eq:lambda}, and set
\begin{equation}\label{even:eq:cyclic-data}
 D_\Phi=\sum_{i=1}^n(m_i-2)+\sum_{i=1}^n\lambda_i.
\end{equation}
If $n\ge2$ and the word is cyclically reduced, then
$\sum_{i=1}^n\lambda_i=2d_\Phi$, so this agrees with the formula for
$D_\Phi$ in Theorem~\ref{thm:intro:shifting}. In general,
\begin{equation}\label{even:eq:dynamics-values}
 \tau^-(\Phi)=-D_\Phi.
\end{equation}
If $\mathscr S$ has at least two members, then
\begin{equation}\label{even:eq:upper-shifting-bound}
\tau^+(\Phi)\ge-u_\Phi\ge-n.
\end{equation}
If $n\ge2$ and the word is cyclically reduced, then
\begin{equation}\label{even:eq:strict-shifting-gap}
\tau^+(\Phi)\ge-D_\Phi+d_\Phi,
\qquad
\tau^+(\Phi)-\tau^-(\Phi)\ge d_\Phi>0.
\end{equation}
\end{theorem}

\begin{proof}
\textbf{Step 1. Calculation of the lower shifting number.}
By \eqref{even:eq:iterated-top},
\[
 \sup\Phi^s(E_n)=d_s=sD_\Phi+2-\lambda_n.
\]
This also covers $n=1$, when $\lambda_1=2$ and $D_\Phi=m_1$.

To compute the lower shifting number, we pass from $E_n$ to a split generator. There is a vector-bundle split generator $G_0$: start with any split generator, represent it by a bounded complex of vector bundles, and take the direct sum of its terms. The original generator belongs to the thick subcategory generated by this direct sum. Put
\[
G=G_0\oplus\bigoplus_{p=1}^N S_p.
\]
We show that every vector bundle $B$ satisfies
\begin{equation}\label{even:eq:bundle-top-bound}
\sup\Phi^s(B)\le d_s.
\end{equation}
Write the $sn$ factors of the repeated word $\Phi^s$ from left to right as $T_{A_1}^{\mu_1},\ldots,T_{A_{sn}}^{\mu_{sn}}$. Thus
\[
\sum_{j=1}^{sn}(\mu_j-2)=s\sum_{i=1}^n(m_i-2),\qquad
\sum_{j=1}^{sn-1}\lambda(A_j,A_{j+1})
=s\sum_{i=1}^n\lambda_i-\lambda_n.
\]
In the expansion of the $\mu_j$ evaluation cones in block $j$, let
$b_j$ count the choices of $Q_{A_j}[1]$; the remaining choices are
identity factors. Thus $0\le b_j\le\mu_j$. For a nonempty selection,
write $\{j:b_j>0\}=\{j_1<\cdots<j_t\}$. Its action on $B$ is
\[
U_{\mathbf b}(B)=
Q_{A_{j_1}}^{\,b_{j_1}}\circ\cdots\circ
Q_{A_{j_t}}^{\,b_{j_t}}(B)
\left[\sum_j b_j\right].
\]
Each retained block contributes $b_j-1$ copies of
$\RHom(A_j,A_j)$, each of highest degree $2$, while its shift
subtracts $b_j$ from the highest degree. Their combined contribution
is therefore $2(b_j-1)-b_j=b_j-2$. Between retained blocks the
contributions are $\lambda(A_{j_a},A_{j_{a+1}})$, and the last block
contributes $\sup\RHom(A_{j_t},B)$ from the input. Hence, for a
nonzero term, the calculation in \eqref{even:eq:vertex-degree} gives
\begin{align*}
\sup U_{\mathbf b}(B)
&=\sum_{a=1}^t(b_{j_a}-2)
+\sum_{a=1}^{t-1}\lambda(A_{j_a},A_{j_{a+1}})
+\sup\RHom(A_{j_t},B)\\
&\le\sum_{j=1}^{sn}(\mu_j-2)
+\sum_{j=1}^{sn-1}\lambda(A_j,A_{j+1})+2
=d_s.
\end{align*}
The last derived Hom has no cohomology above degree $2$, since both entries are vector bundles on a surface. The term indexed by the empty subset is $B$ in degree zero, and $d_s\ge2$ by the repeated-word calculation above. The filtration by the number of selected factors proves \eqref{even:eq:bundle-top-bound}.

Since $G$ is a vector bundle and $E_n$ is a direct summand of $G$, we obtain
\[
d_s=\sup\Phi^s(E_n)\le\sup\Phi^sG\le d_s.
\]
Equation~\eqref{even:eq:shifting-cohomology} therefore gives
\[
\tau^-(\Phi)=-\lim_{s\to\infty}\frac{d_s}{s}=-D_\Phi.
\]

\textbf{Step 2. A lower bound for the upper shifting number.}
Assume $N\ge2$. For the objects considered in Theorem~\ref{even:thm:word}, write
\[
a(W)=\min_{1\le p\le N}\nu_p(W).
\]
Suppose $\nu(V)\notin\mathcal V$, $W=T_{S_u}^{r}(V)$, and the next
factor applied is $T_{S_t}^{m}$, with $r,m\ge2$. We will prove in \eqref{even:eq:ordered-min-nu-step} that
$a(T_{S_t}^{m}W)\le a(W)$ if $t\ge u$, and $a(T_{S_t}^{m}W)\le a(W)+1$ if $t<u$.
Iterating this estimate will give $\tau^+(\Phi)\ge-u_\Phi$.
We first prove the weaker bound that, whenever $\nu(W)\notin\mathcal V$,
\begin{equation}\label{even:eq:min-nu-step}
a(T_{S_t}^{m}W)\le a(W)+1\qquad(m\ge2).
\end{equation}
Set $h_p=\nu_p(W)$ and $a=a(W)=\min_p h_p$, the minimum for the input $W$ before applying $T_{S_t}^{m}$. For finite $h_t$, equations \eqref{even:eq:first-degree}--\eqref{even:eq:witness} give the following formula. It also holds if $h_t=+\infty$, since the twist then fixes $W$:
\begin{equation}\label{even:eq:nu-recurrence-dynamics}
h_p\ne h_t+2\delta_{p>t}\quad\Longrightarrow\quad
\nu_p(T_{S_t}^{m}W)=\min\{h_p,h_t+2\delta_{p>t}-1\}
\qquad(p\ne t).
\end{equation}
If $h_t>a$, choose $p$ with $h_p=a$; then $p\ne t$ and \eqref{even:eq:nu-recurrence-dynamics} gives $\nu_p(T_{S_t}^{m}W)=a$.
If $h_t=a$ and some $p<t$ has $h_p>a$, the same formula gives $\nu_p(T_{S_t}^{m}W)=a-1$.
In the remaining case $h_p=a$ for every $p\le t$. Since $\nu(W)\notin\mathcal V$, there is $p>t$ with $h_p\ne a+2$, and
\[
\nu_p(T_{S_t}^{m}W)=\min\{h_p,a+1\}\le a+1.
\]
These three cases prove \eqref{even:eq:min-nu-step}.

We refine this bound by comparing $u$ and $t$ when a power of $T_{S_u}$ is followed by a power of $T_{S_t}$. If $W'=T_{S_t}^{m}W$ with $\nu(W)\notin\mathcal V$, then
\begin{equation}\label{even:eq:last-centre-not-minimal}
a(W')<\nu_t(W').
\end{equation}
Indeed, for finite $h_t$, equations \eqref{even:eq:centre-shift} and
\eqref{even:eq:min-nu-step} give $a(W')\le a(W)+1\le h_t+1<h_t+m=\nu_t(W')$.
If $h_t=+\infty$, then $W'\simeq W$ and $a(W')=a(W)<+\infty=\nu_t(W')$.
Now suppose $W=T_{S_u}^{r}(V)$, where $r\ge2$: the preceding step applied $T_{S_u}^{r}$ to $V$, and the next step applies $T_{S_t}^{m}$ to $W$. By \eqref{even:eq:last-centre-not-minimal} at the preceding step, $h_u=\nu_u(W)>a(W)$. Assume $t\ge u$. If $h_t>a(W)$, choose $p$ with $h_p=a(W)$. Then $p\ne t$ and $h_p<h_t+2\delta_{p>t}$. Since $h_t\ge a(W)+1$, \eqref{even:eq:nu-recurrence-dynamics} gives
\[
\begin{aligned}
a(T_{S_t}^{m}W)&\le\nu_p(T_{S_t}^{m}W)\\
&=\min\{a(W),h_t+2\delta_{p>t}-1\}=a(W).
\end{aligned}
\]
If $h_t=a(W)$, then $t>u$ and $h_u>a(W)$, so \eqref{even:eq:nu-recurrence-dynamics} with $p=u<t$ gives $a(T_{S_t}^{m}W)\le a(W)-1$. Together with \eqref{even:eq:min-nu-step}, this proves
\begin{equation}\label{even:eq:ordered-min-nu-step}
a(T_{S_t}^{m}W)\le a(W)+\delta_{t<u}.
\end{equation}

Choose $F\in\mathscr S$ with $F\ne E_n$. Let $M_\ell$ be the result of applying to $F$ the first $\ell$ functors in the sequence
\[
T_{E_n}^{m_n},\ldots,T_{E_1}^{m_1},\quad
T_{E_n}^{m_n},\ldots,T_{E_1}^{m_1},\quad\ldots
\]
in the order shown. The proof of Theorem~\ref{even:thm:word} gives $\nu(M_\ell)\notin\mathcal V$ for every $\ell\ge1$.

The initial input satisfies $\nu(F)\in\mathcal V$, so we verify the
strict inequality after the first block directly. Write $F=S_f$ and
$E_n=S_t$, where $f\ne t$, so $M_1=T_{S_t}^{m_n}F$. By
\eqref{even:eq:line-hom},
\[
\nu_f(F)=0,\qquad
\nu_t(F)+2\delta_{f>t}
=2\delta_{t>f}+2\delta_{f>t}=2.
\]
Equations \eqref{even:eq:first-degree}--\eqref{even:eq:witness} and
\eqref{even:eq:centre-shift} therefore give
\[
\nu_f(M_1)=\min\{0,2-1\}=0,\qquad
\nu_t(M_1)=2\delta_{t>f}+m_n\ge2.
\]
Hence
\[
a(M_1)\le\nu_f(M_1)=0<\nu_t(M_1).
\]
Since $\nu(M_\ell)\notin\mathcal V$ for $\ell\ge1$,
\eqref{even:eq:last-centre-not-minimal} gives the corresponding strict
inequality after every later block. Thus
\eqref{even:eq:ordered-min-nu-step} applies starting with the second block.
Among the first $sn$ blocks in order of application, there are at most $su_\Phi$ adjacent pairs $T_{S_u}^r,T_{S_t}^m$ with $u>t$.
Since the twists act from right to left, each such decrease is an ascent
when the word is read from left to right. Hence
\[
a(M_{sn})\le a(M_1)+su_\Phi.
\]
For any locally free $S_p$,
\[
\RHom(S_p,M)=\mathbf R\Gamma(X,S_p^\vee\otimes M)
\in D^{\ge\inf M}(\CC),
\qquad \inf M\le\nu_p(M).
\]
Because $M_{sn}=\Phi^sF$ and $F$ is a direct summand of $G$, it follows that
\[
\inf\Phi^sG\le\inf\Phi^sF\le a(M_{sn})
\le su_\Phi+a(M_1).
\]
Taking the limit in \eqref{even:eq:shifting-cohomology} proves $\tau^+(\Phi)\ge-u_\Phi$.

\textbf{Step 3. Proof of the strict shifting-number gap.}
Assume $n\ge2$ and the word is cyclically reduced. Read the indices in the
order in which the twists are applied, and divide the sequence into maximal
strictly decreasing segments. Consider one such segment
\[
\begin{gathered}
W_0=W,\qquad W_j=T_{S_{t_j}}^{\mu_j}W_{j-1}
\quad(1\le j\le\ell),\\
t_1>t_2>\cdots>t_\ell,\quad\mu_j\ge2,
\end{gathered}
\]
where $\nu(W)\notin\mathcal V$. By \eqref{even:eq:invariant}, $\nu(W_j)\notin\mathcal V$ for $0\le j\le\ell$. We claim
\begin{equation}\label{even:eq:decreasing-segment-bound}
a(W_\ell)\le a(W_0)+1+\sum_{j=1}^{\ell}(\mu_j-2).
\end{equation}
Put $a_0=a(W_0)$. If $a(W_j)\le a_0$ for every $j$, there is nothing to prove. Otherwise, let $j$ be the first index with $a(W_j)>a_0$. Equation~\eqref{even:eq:min-nu-step} and integrality imply
\[
a(W_{j-1})=a_0,\qquad a(W_j)=a_0+1.
\]
Only the third case in the proof of \eqref{even:eq:min-nu-step} can increase the minimum. It supplies an index $p>t_j$ such that
\[
\nu_p(W_j)\le a_0+1,
\qquad\text{hence}\qquad \nu_p(W_j)=a_0+1.
\]
We follow this coordinate through the remaining blocks, changing the chosen index when necessary. At step $r$, where $j<r\le\ell$, we apply $T_{S_{t_r}}^{\mu_r}$ to $W_{r-1}$ to obtain $W_r$. Let $p>t_r$ be the currently chosen index, and put $b=\nu_p(W_{r-1})$ and $h_{t_r}=\nu_{t_r}(W_{r-1})$. Equations \eqref{even:eq:nu-recurrence-dynamics} and \eqref{even:eq:centre-shift} give
\[
\begin{aligned}
b\ne h_{t_r}+2&\quad\Longrightarrow\quad
\nu_p(W_r)=\min\{b,h_{t_r}+1\}\le b,\\
b=h_{t_r}+2&\quad\Longrightarrow\quad
\nu_{t_r}(W_r)=h_{t_r}+\mu_r=b+\mu_r-2.
\end{aligned}
\]
In the first case retain index $p$; in the second choose index $t_r$. The remaining twists have indices $t_{r+1},\ldots,t_\ell$. For every $r<q\le\ell$, we have $p>t_r>t_q$, so either choice is larger than each of these indices. In the first case, the chosen coordinate satisfies $\nu_p(W_r)\le b\le b+\mu_r-2$, since $\mu_r\ge2$; in the second case, it satisfies $\nu_{t_r}(W_r)=b+\mu_r-2$. Induction proves \eqref{even:eq:decreasing-segment-bound}, since
\[
a(W_\ell)\le a_0+1+\sum_{r=j+1}^{\ell}(\mu_r-2)
\le a_0+1+\sum_{r=1}^{\ell}(\mu_r-2).
\]

Return to the first $sn$ blocks applied to $F$. After the first block, partition the remaining blocks into maximal segments with strictly decreasing indices $t_1>\cdots>t_\ell$ in the order of application. An increase in the order of application corresponds to a descent in the displayed cyclic word, so there are at most $sd_\Phi+1$ such segments. Applying \eqref{even:eq:decreasing-segment-bound} to each segment gives
\[
a(M_{sn})\le a(M_1)+sd_\Phi+1
+s\sum_{i=1}^n(m_i-2).
\]
Consequently
\[
\inf\Phi^sG\le\inf\Phi^sF\le a(M_{sn})
\le s(D_\Phi-d_\Phi)+a(M_1)+1,
\]
because $\sum_i\lambda_i=2d_\Phi$. Taking limits proves
\[
\tau^+(\Phi)\ge-D_\Phi+d_\Phi,
\qquad
\tau^+(\Phi)-\tau^-(\Phi)\ge d_\Phi.
\]
Since $d_\Phi\ge1$, this proves \eqref{even:eq:strict-shifting-gap} for all $m_i\ge2$.
\end{proof}

For every cyclically reduced word with $n\ge2$, Theorem~\ref{even:thm:dynamics} gives the quantitative strict inequality
\begin{equation}\label{even:eq:shifting-gap-bound}
\tau^+(\Phi)-\tau^-(\Phi)
\ge\max\left\{d_\Phi,\,
\sum_{i=1}^n(m_i-2)+3d_\Phi-n\right\}>0.
\end{equation}

For example, take $S_1=\OO_X$, $S_2=\OO_X(H)$ and $S_3=\OO_X(2H)$
with $H$ ample, as in Section~\ref{even:subsec:line-bundles}, and take all
three exponents equal to two. Changing the index sequence from $(1,3,2)$
to $(1,2,3)$ changes the lower shifting number from $-4$ to $-2$ and
the lower bound for $\tau^+(\Phi)-\tau^-(\Phi)$ in
\eqref{even:eq:shifting-gap-bound} from $3$ to $1$.

The strict gap between the upper and lower shifting numbers gives us some
information about polynomial categorical entropy. Indeed, we have the following proposition.

\begin{proposition}\label{even:prop:zero-polynomial}
Let $\Phi=T_{E_1}^{m_1}\circ\cdots\circ T_{E_n}^{m_n}$ satisfy the
hypotheses of Theorem~\ref{even:thm:dynamics}, with $n\ge1$ and
all $m_i\ge2$. If $\hcat(\Phi)=0$, then $\hpol(\Phi)\ge1$.
\end{proposition}

\begin{proof}
By conjugation invariance (Proposition~\ref{p3:2.11}), we may cyclically
reduce the word. For a single power $T_S^m$, the calculation
following Corollary~\ref{even:cor:entropy-bound} gives $\hpol(T_S^m)=1$.
We now assume that the word has at least two factors.

Fix a split generator $G$ of $\Db(X)$ and put $M_s=\Phi^sG$ for $s\ge1$.
By \eqref{even:eq:shifting-cohomology} and Theorem~\ref{even:thm:dynamics},
\[
 \lim_{s\to\infty}\frac{\sup M_s-\inf M_s}{s}
 =\tau^+(\Phi)-\tau^-(\Phi)>0.
\]
We show that the number of degrees in which $M_s$ has nonzero standard
cohomology also grows at least linearly. Put
$d=\max\{k:\Ext^k(G,G)\ne0\}$. This is finite, and $d\ge2$ because
$\Ext^2(G,G)\simeq\Hom(G,G)^\vee$.

Let $a<b$ be consecutive degrees in which $M_s$ has nonzero cohomology.
We claim that $b-a\le d$ for every $s$. Suppose that $b-a>d$.
The standard truncations give a
triangle
\[
 L=\tau_{\le a}M_s\longrightarrow M_s\longrightarrow
 U=\tau_{\ge b}M_s\longrightarrow L[1].
\]
For $k\le d$, the object $U[k]$ lies in $D^{\ge b-k}(X)$ with
$b-k>a$, so $\Hom(L,U[k])=0$. In particular, Serre duality on $X$ gives
$\Hom(U,L[1])\simeq\Hom(L,U[1])^\vee=0$, and the triangle splits.
For $k>d$, the group $\Hom(L,U[k])$ is therefore a direct summand of
\[
 \Hom(M_s,M_s[k])\simeq\Hom(G,G[k])=0.
\]
Thus $\Hom(L,U[k])=0$ for every $k$, and Serre duality gives
$\Hom(U,L[k])=0$ for every $k$ as well. Since $L$ and $U$ are both
nonzero and $L\oplus U\simeq M_s$ is a split generator, this would give
an orthogonal decomposition
$\Db(X)=\operatorname{thick}(L)\oplus\operatorname{thick}(U)$,
contradicting the indecomposability of $\Db(X)$
\cite[Remark~3.3]{Fan}. Hence $b-a\le d$.

Let $k_s$ be the number of nonzero cohomology degrees of $M_s$.
Summing the bound over consecutive degrees gives
$\sup M_s-\inf M_s\le d(k_s-1)$.
Choose a geometric stability condition $\sigma=(Z,\mathcal P)$ whose
heart is a tilt of $\Coh(X)$ as in \cite[\S6 and Proposition~7.1]{Bri},
and let $A_1,\ldots,A_{r_s}$ be the
Harder--Narasimhan factors of $M_s$. Each $A_j$ is a shift of an object
of this heart, so its standard cohomology is supported in at most two
consecutive degrees. The long exact cohomology sequences of the
filtration triangles show that every nonzero cohomology degree of $M_s$
occurs in at least one $A_j$. Consequently
\[
 2r_s\ge k_s\ge 1+\frac{\sup M_s-\inf M_s}{d}.
\]
In particular, $r_s\ge c s$ for some $c>0$ and all sufficiently large $s$.

As in \cite[Remark~2.9 and the proof of Proposition~3.12(iii)]{Fan},
the support property gives a constant $c_\sigma>0$ such that
$|Z(A)|\ge c_\sigma$ for every nonzero $\sigma$-semistable object $A$.
Thus the mass of $M_s$ satisfies
\[
 m_\sigma(M_s)=\sum_{j=1}^{r_s}|Z(A_j)|\ge c_\sigma r_s.
\]
Mass is invariant under shifts, additive on direct sums and subadditive
on triangles. Applying these properties to each tower in
Definition~\ref{p3:2.4} gives
$m_\sigma(M_s)\le m_\sigma(G)\delta_0(G,M_s)$.
It follows that $\delta_0(G,\Phi^sG)\ge c' s$ for some $c'>0$ and all
sufficiently large $s$. Since $\hcat(\Phi)=0$, the definition of
polynomial categorical entropy now gives
\[
 \hpol(\Phi)=\limsup_{s\to\infty}
 \frac{\log\delta_0(G,\Phi^sG)}{\log s}\ge1 .
\]
\end{proof}

For a K3 surface of Picard rank one, Fan and Lai ask whether
$\hcat(T_S\circ\Psi)=0$ implies $\hpol(T_S\circ\Psi)>0$ for every
spherical object $S$ and every autoequivalence $\Psi$ acting as
$\pm\mathrm{id}$ on the numerical Mukai lattice \cite[Question~6.7]{FanLai}.
Proposition~\ref{even:prop:zero-polynomial} gives the stronger bound
$\hpol(T_S\circ\Psi)\ge1$ when $T_S\circ\Psi$ is a positive product
satisfying its hypotheses and has zero categorical entropy.
In a forthcoming paper, we will answer their question affirmatively in full.

\end{document}